\documentclass[11pt,a4paper]{article}

\usepackage[margin=28mm]{geometry}
\usepackage[T1]{fontenc}
\usepackage{lmodern}
\usepackage{microtype}
\usepackage{indentfirst}
\usepackage{amsmath,amssymb,amsthm}
\usepackage{xcolor}
\usepackage{hyperref}

\colorlet{urlcolour}{cyan!70!black}
\hypersetup{
  colorlinks=true,
  linkcolor=red,
  citecolor=blue,
  urlcolor=urlcolour,
  pdftitle={Heavy cycles in Eulerian digraphs},
  pdfauthor={Hanzhi Bai, Xiaohan Wu}
}

\newtheoremstyle{paperplain}
  {6pt}{6pt}{\itshape}{}{\bfseries}{.}{0.5em}
  {\thmname{#1}\thmnumber{ \textcolor{red}{#2}}\thmnote{ #3}}
\theoremstyle{paperplain}
\newtheorem{theorem}{Theorem}[section]
\newtheorem{conjecture}[theorem]{Conjecture}
\newtheorem{question}[theorem]{Question}
\newtheorem{corollary}[theorem]{Corollary}
\newtheorem{proposition}[theorem]{Proposition}
\newtheorem{lemma}[theorem]{Lemma}

\newcommand{\E}{\mathbb{E}}
\newcommand{\ind}{\mathbf{1}}

\title{A proof of the Bollobás–Scott conjecture on heavy cycles}
\author{Hanzhi Bai\thanks{School of Mathematics, Shandong University, Jinan, China. \texttt{bhz@mail.sdu.edu.cn},  Supported by the National Natural Science Foundation of China (Grant No. 12571373) and the Scientific and Technological Research Program of Chongqing Municipal Education Commission (Grant No. KJZD-K202502601). }
\and Xiaohan Wu\thanks{School of Mathematical Sciences, Nankai University. \texttt{xiaohanwu@mail.nankai.edu.cn}}
}
\date{}

\begin{document}
\maketitle

\begin{abstract}
A digraph is Eulerian if its underlying graph is connected and every vertex has the same indegree and outdegree. Bollob\'as and Scott [J.\ Combin.\ Theory Ser.\ B \textbf{66} (1996), 283--292] conjectured that an Eulerian digraph on $n$ vertices with at least one edge and nonnegative edge weights of total weight $W$ contains a directed cycle of weight at least $cW/(n-1)$, where $c>0$ is an absolute constant.

We establish a weighted cycle theorem for nonzero nonnegative circulations. Given a digraph $D$, a nonzero nonnegative circulation $f$ on $D$, and a nonnegative edge-weighting $w$, write $W(f,w)=\sum_{e\in E(D)}f(e)w(e)$ and $S(f)=\sum_{v\in V(D)}\max_{e\ni v}f(e)$. We prove that $D$ contains a directed cycle $C$ with positive flow on every edge and $w(C)\ge cW(f,w)/S(f)$, where $c>0$ is absolute. Equivalently, $f$ admits a decomposition into directed cycles with total coefficient at most $S(f)/c$. For rational input, such a cycle can be found by a randomized algorithm in expected polynomial time.

Taking unit flows proves the Bollob\'as--Scott conjecture. It also answers affirmatively a question of Knierim, Larcher, Martinsson and Noever [J.\ Combin.\ Theory Ser.\ B \textbf{148} (2021), 125--148]: every Eulerian digraph whose outgoing edge weights sum to one at each vertex contains a directed cycle of weight at least $c$. Furthermore, taking unit edge weights yields a directed cycle of length at least $cm/n$ in every Eulerian digraph with $n$ vertices and $m$ edges, answering affirmatively a question of Huang, Ma, Shapira, Sudakov and Yuster [Combin.\ Probab.\ Comput.\ \textbf{22} (2013), 859--873].
\end{abstract}

\section{Introduction}
\label{sec:introduction}

Throughout this paper, digraphs are finite and have no loops or parallel edges. Opposite edges are allowed and form a directed cycle of length two. For a vertex $v$ of a digraph $D$, write $d_D^+(v)$ and $d_D^-(v)$ for the numbers of edges directed from and to~$v$, respectively. We call $D$ \emph{Eulerian} if its underlying graph is connected and $d_D^+(v)=d_D^-(v)$ for every~$v$. Given an edge weighting~$w$, let $w(F)=\sum_{e\in E(F)}w(e)$ for every subdigraph $F$, where $E(F)$ is its edge set. Paths and cycles in digraphs are directed.

For undirected graphs, Erd\H{o}s and Gallai~\cite{EG} gave a lower bound on the length of a longest cycle in terms of the average degree. Bondy and Fan~\cite{BF} obtained a weighted analogue for $2$-edge-connected graphs. Strong connectivity alone allows dense digraphs whose cycles are all short. Bollob\'as and Scott~\cite[Section~2]{BS} take a complete tripartite graph with two equally large parts and a single vertex in the third. They direct the edges from the first part to the second, from the second part to the single vertex, and from that vertex to the first part. The resulting digraph is strongly connected and every cycle has length three. The degree equalities impose a stronger condition. Summing them over a vertex set shows that equally many edges cross its cut in each direction.

Bondy conjectured that every edge-weighted digraph in which the weights of the edges directed from each vertex sum to at least one contains a directed path of weight at least one. Bollob\'as and Scott~\cite{BS} proved this conjecture. The analogous assertion for directed cycles, however, is false. Indeed, Bollob\'as and Scott gave a construction, previously found by Spencer, in which the weights of the edges directed from each vertex sum to one, while the maximum weight of a directed cycle tends to zero. This shows that a local condition on outgoing edge weights alone is insufficient to guarantee a heavy directed cycle. Motivated by this, Bollob\'as and Scott proposed the following conjecture under the Eulerian condition~\cite[Conjecture~6]{BS}.

\begin{conjecture}
\label{conj:BS}
There is an absolute constant $c>0$ with the following property. Let $D$ be a digraph on $n$ vertices with at least one edge and $d_D^+(v)=d_D^-(v)$ for every $v\in V(D)$. Then for every nonnegative edge weighting~$w$, there is a cycle $C$ in $D$ with $w(C)\ge c\,w(D)/(n-1)$.
\end{conjecture}

A partition into $O(n)$ cycles, as studied by Bienia and Meyniel~\cite{BM}, Dean~\cite{Dean}, and Bollob\'as and Scott~\cite[Conjecture~7]{BS}, would prove Conjecture~\ref{conj:BS} by averaging. K\"uhn and Osthus~\cite{KO} obtained partitions into Hamilton cycles for sufficiently large orientations of complete graphs in which all vertices have the same outdegree. Knierim, Larcher, Martinsson and Noever~\cite[Theorem~1.8]{KLMN} gave partitions into $O(n\log(2+\Delta))$ cycles, where $\Delta$ is the maximum outdegree, yielding the conjectured weight up to a logarithmic factor. They also improved the bounds of Li and Zhang~\cite{LZ} under a lower bound on the sum of outgoing weights at each vertex. They posed the following question~\cite[Question~5.2]{KLMN}.

\begin{question}
\label{que:KLMN}
In an Eulerian digraph with nonnegative edge weights, suppose the weights of the edges directed from each vertex sum to one. Is there an absolute constant $c>0$ such that the digraph always contains a cycle of weight at least $c$?
\end{question}

With unit weights, Conjecture~\ref{conj:BS} asks for a lower bound on cycle length that is linear in the average outdegree $d=|E(D)|/n$. Huang, Ma, Shapira, Sudakov and Yuster~\cite{HMSSY} obtained a square-root bound in general and the conjectured order for dense digraphs with $d$ linear in~$n$. They also suggested that a linear bound should hold for paths starting at any prescribed vertex~\cite[p.~873]{HMSSY}, which leads to the following question.

\begin{question}
\label{que:HMSSY}
Is there an absolute constant $c>0$ such that, in every Eulerian digraph on $n$ vertices with $m$ edges, each vertex starts a path of length at least $cm/n$?
\end{question}

Ai, Gutin, He and Yeo~\cite{AGHY} improved the leading constant in the square-root bound for cycles. Janzer, Sudakov and Tomon~\cite[Theorem~1.2]{JST} proved that every vertex of an Eulerian digraph with average outdegree $d$ starts a path of length $\Omega(d^{1/2+1/40})$. For paths with a freely chosen starting vertex, Knierim, Larcher and Martinsson~\cite{KLM} obtained a bound within a logarithmic factor of the average outdegree. Mubayi and Verstra\"ete~\cite[Theorem~2.2]{MV} showed that a digraph satisfying the degree equalities and having average outdegree greater than $t-1$ contains every orientation of every tree with $t$ edges. Riordan and Scott~\cite[Theorem~5]{RS} gave a shorter proof. In particular, such a digraph with average outdegree $d$ contains a directed path of length at least $\lceil d\rceil$.

We prove a bound under a balance condition on the flows on the edges. Given a nonnegative function $f$ on $E(D)$, set $f(uv)=0$ if $uv\notin E(D)$. We call $f$ a \emph{nonnegative circulation} if $\sum_{u\in V(D)}f(uv)=\sum_{u\in V(D)}f(vu)$ for every~$v$. Let $D_f$ be the spanning subdigraph of $D$ formed by the edges $e$ with $f(e)>0$. Write $M_v$ for the maximum of $f(e)$ over edges incident with $v$, with $M_v=0$ if there are no such edges. Put $S(f)=\sum_{v\in V(D)}M_v$ and, for an edge weighting $w$, put $W(f,w)=\sum_{e\in E(D)}f(e)w(e)$.

\begin{samepage}
\begin{theorem}
\label{thm:circulation}
There is an absolute constant $c>0$ for which both bounds below hold for every digraph $D$ and every nonzero nonnegative circulation $f$ on $D$. Each bound, when assumed for all such $D$ and $f$, implies the other with the same constant.
\begin{enumerate}
\renewcommand{\labelenumi}{(\alph{enumi})}
\item For every nonnegative edge weighting $w$, there is a cycle $C$ in $D_f$ such that
\begin{equation}
\label{eq:circulation-cycle}
w(C)\ge c\frac{W(f,w)}{S(f)}\,.
\end{equation}
\item Let $\mathcal C$ be the set of cycles in $D_f$. There are nonnegative coefficients $\alpha_C$ for $C\in\mathcal C$ such that $\sum_{C\in\mathcal C}\alpha_C\le S(f)/c$ and
\begin{equation*}
\sum_{\substack{C\in\mathcal C\\e\in E(C)}}\alpha_C=f(e)
\end{equation*}
for every $e\in E(D)$.
\end{enumerate}
For rational $f$ and nonnegative rational $w$, a randomized algorithm finds a cycle satisfying~\eqref{eq:circulation-cycle} in expected polynomial time.
\end{theorem}
\end{samepage}

Both bounds are best possible up to absolute constant factors. Take the digraph with both edges between every pair of distinct vertices and let $f(e)=w(e)=1$ for every edge. Then $S(f)=n$ and $W(f,w)=n(n-1)$, while every cycle has weight at most $n$. Any nonnegative coefficients satisfying the edge equalities in the theorem sum to at least $n-1$, since each cycle has at most $n$ edges.

Let $D$ be a digraph on $n$ vertices with equal indegree and outdegree at every vertex. If $D$ has an edge, apply the second assertion of Theorem~\ref{thm:circulation} with $f(e)=1$ on every edge. The resulting nonnegative cycle coefficients satisfy $\sum_{C:\,e\in E(C)}\alpha_C=1$ for each edge~$e$ and $\sum_C\alpha_C\le n/c=O(n)$, since $S(f)\le n$. The empty family suffices when $D$ has no edges. This gives a fractional version of the conjecture of Bollob\'as and Scott on edge partitions into at most $k(n-1)$ cycles for an absolute integer $k$~\cite[Conjecture~7]{BS}. They also discuss Seymour's result on fractional cycle partitions of $2$-edge-connected undirected graphs~\cite[Section~3]{BS}.

Taking $f(e)=1$ for every edge yields the following consequence of the weighted bound.

\begin{corollary}
\label{thm:cycle}
There is an absolute constant $c>0$ with the following property. Let $D$ be a digraph on $n$ vertices with at least one edge and $d_D^+(v)=d_D^-(v)$ for every $v\in V(D)$. For every nonnegative edge weighting~$w$, there is a cycle $C$ in $D$ such that
\begin{equation}
\label{eq:cycle}
w(C)\ge c\frac{w(D)}{n}\,.
\end{equation}
\end{corollary}

Since $n\le 2(n-1)$, Corollary~\ref{thm:cycle} proves Conjecture~\ref{conj:BS}. For the weights in Question~\ref{que:KLMN}, we have $w(D)=n$, so the corollary gives the required cycle of weight at least $c$.

Applying Corollary~\ref{thm:cycle} with unit weights and joining a prescribed vertex to a long cycle answers Question~\ref{que:HMSSY} affirmatively.

\begin{corollary}
\label{cor:rooted-path}
There is an absolute constant $c>0$ such that every vertex of an Eulerian digraph on $n$ vertices with $m$ edges starts a path of length at least $cm/n$.
\end{corollary}

Fix a vertex in each component of the underlying graph of $D_f$ that contains an edge, and let $G$ be the subdigraph of $D_f$ induced by a random set of vertices. By measuring distances to and from the fixed vertices in terms of the number of sampled inner vertices, we divide paths in $G$ into subpaths that can be closed to cycles in $D_f$. A weighted form of the averaging argument of Mubayi and Verstra\"ete~\cite[Section~3]{MV} gives vertex labels $s_v\in[0,1]$. Summing the inequalities for the edges brings in the flow-weighted sum $Q_G(s)$ of the differences $s_u-s_v$ along edges~$uv$.

Inequality~\eqref{eq:ordered-average} also bounds the contribution from edges on which the label increases. A bound on $Q_G(s)-T_G(s)/2$ therefore suffices, where $T_G(s)$ is the flow-weighted sum of the absolute label differences. Since the labels depend on the sample, we bound the expected maximum of this expression over all labels. A random threshold applied to all labels reduces the maximum to cuts, and a matrix inequality bounds its expectation in terms of $S(f)$.

\paragraph{Organization of the paper.}
Section~\ref{sec:preliminaries} records the notation and the consequences of the circulation equalities used in the proof. Section~\ref{sec:main-proof} proves the weighted cycle bound and gives the algorithm. Section~\ref{sec:cut-proof} establishes the cut estimate using a matrix inequality proved in Section~\ref{sec:matrix-proof}. Section~\ref{sec:fractional} establishes the equivalence in Theorem~\ref{thm:circulation} and proves Corollaries~\ref{thm:cycle} and~\ref{cor:rooted-path}.

\section{Preliminaries}
\label{sec:preliminaries}

For a digraph $D$, let $V(D)$ and $E(D)$ be its vertex and edge sets. We write $uv$ for the edge directed from $u$ to $v$. The underlying graph has vertex set $V(D)$ and joins two distinct vertices if there is an edge between them in either direction. For $B\subseteq V(D)$, the induced subdigraph $D[B]$ has vertex set $B$ and all edges of $D$ with both ends in $B$.

Walks follow the directions of the edges. In the length or weight of a walk, edges are counted with multiplicity. A path is a walk with distinct vertices, and a cycle is a closed walk of positive length whose only repetition is the return to its starting vertex. The inner vertices of a path are the vertices other than its ends. A single vertex forms a path of length zero.

For $X\subseteq V(D)$, the edges crossing the cut defined by $X$ have one end in $X$ and the other in $V(D)\setminus X$. If $f$ is a nonnegative circulation, then summing the circulation equalities over $X$ shows that the total flow across the cut is the same in each direction. More generally, for any real numbers $a_v$ we have
\begin{equation}
\label{eq:balance}
\sum_{uv\in E(D)}f(uv)(a_v-a_u)=0\,.
\end{equation}
Indeed, the coefficient of $a_v$ is the total flow into $v$ minus the total flow out of $v$.

In $D_f$, the set of vertices reachable from a fixed vertex has no edge directed out of it. By the cut equality it has no edge directed into it either. Hence every component of the underlying graph of $D_f$ induces a strongly connected subdigraph, in which any ordered pair of vertices can be joined by a path. In particular, every edge of $D_f$ lies on a cycle. This also shows that any Eulerian digraph is strongly connected by taking $f(e)=1$ for every edge.

Every nonnegative circulation is a nonnegative linear combination of cycles in $D_f$. If $f$ is nonzero, take a cycle in $D_f$ and subtract the smallest flow on that cycle from all its edges. The remainder is a nonnegative circulation with fewer edges of positive flow. Iterating gives the asserted combination with the subtracted flows as coefficients.

For an event $\mathcal A$ we write $\ind_{\mathcal A}$ for its indicator. We write $\E$ for expectation and $\E[\,\cdot\mid\cdot\,]$ for conditional expectation. All logarithms are natural and the implicit constants in asymptotic notation are absolute.

\section{The weighted cycle bound}
\label{sec:main-proof}

In this section we work in $D_f$, so we may assume that $f$ is positive on every edge of $D$. Choose a fixed vertex in each component with an edge. For a set $B\subseteq V(D)$, we measure distances to and from these vertices by counting inner vertices in $B$. The next lemma uses these distances to divide paths in $D[B]$ into subpaths that can be closed to cycles in $D$.

\begin{lemma}
\label{lem:paths}
Let $f$ be a nonzero nonnegative circulation on $D$. Suppose that $f$ is positive on every edge of $D$. For every $B\subseteq V(D)$ there are nonnegative integers $z(uv)$ such that every path $P$ of positive length in $D[B]$ is the concatenation of at most $1+\sum_{uv\in E(P)}z(uv)$ subpaths of positive length, each lying in a cycle of $D$. If each vertex belongs to $B$ independently with probability $1/2$, we have
\begin{equation}
\label{eq:path-penalty}
\E\sum_{uv\in E(D)}f(uv)z(uv)\le 3S(f)\,.
\end{equation}
\end{lemma}

\begin{proof}
In each component with an edge let $r$ be the chosen vertex. For a vertex $v$ in this component, let $h_v$ be the minimum number of inner vertices in $B$ on an $r$--$v$ path, and let $k_v$ be the corresponding minimum for $v$--$r$ paths. These paths exist by strong connectivity, and $h_r=k_r=0$. Set $h_v=k_v=0$ at isolated vertices. For each edge $uv$ of the component put
\begin{equation*}
z(uv)=\ind_{\{u=r\}}+\ind_{\{h_u>h_v\}}+\ind_{\{k_u<k_v\}}\,.
\end{equation*}

To bound the contribution of the second term, give an edge $uv$ auxiliary length $\ind_{\{u\in B\setminus\{r\}\}}$. The distance from $r$ to $v$ for these lengths is $h_v$. Appending $uv$ to a path attaining $h_u$ and erasing closed subwalks gives $h_v-h_u\le\ind_{\{u\in B\setminus\{r\}\}}$. In particular, every strict increase is by one.

Fix $v$ and consider pairs $(B,u)$ with $uv\in E(D)$ and $h_u<h_v$. For such a pair, $u\in B\setminus\{r\}$. Write $B'=B\setminus\{u\}$. Appending $uv$ to a path attaining~$h_u$ and erasing closed subwalks shows that the new distance to $v$ is at most $h_u<h_v$. Every path attaining the new distance therefore contains $u$, since a path avoiding $u$ has the same auxiliary length for $B$ and $B'$. Among the paths attaining this distance choose one with the fewest edges, breaking ties by a fixed rule. If its segment from $u$ to $v$ had more than one edge, we could replace it by the edge $uv$, which has auxiliary length zero for $B'$. This would give a path of no greater auxiliary length with fewer edges. Thus $u$ is its penultimate vertex. This determines $u$ from $B'$ and $v$, so the pairs $(B,u)$ have distinct images $B'$.

Each $B$ has probability $2^{-|V(D)|}$, and $f(uv)\le M_v$. Thus the expected sum of $f(uv)$ over edges $uv$ entering $v$ with $h_u<h_v$ is at most $M_v$. By~\eqref{eq:balance}, applied to the values $h_v$, the sum of $f(uv)(h_u-h_v)$ over strict decreases equals the sum of $f(uv)$ over strict increases. Since a strict decrease has size at least one, the expected contribution of the second term in $z(uv)$ is at most $S(f)$. Reversing the edges gives the same estimate for the third term. Finally, the edges directed from $r$ have distinct terminal vertices, so their total flow is at most the sum of $M_v$ over their terminal vertices. Summing over the components proves~\eqref{eq:path-penalty}.

Divide $P$ at each inner vertex that is $r$, at the terminal vertex of each edge with $h_u>h_v$ and at the initial vertex of each edge with $k_u<k_v$. Use each division only once and disregard the ends of $P$. The number of resulting subpaths is at most $1+\sum_{uv\in E(P)}z(uv)$. Let $x$ and $y$ be the ends of one of them. Each of its inner vertices $v$ belongs to $B\setminus\{r\}$ and satisfies $h_v\ge h_x$ and $k_v\ge k_y$. Indeed, a decrease in $h$ can occur only on the last edge of the subpath, and an increase in $k$ can occur only on its first edge. A path attaining $h_x$ avoids $v$, since passing through $v$ would require at least $h_v+1$ inner vertices in $B$. The same argument in the reverse digraph shows that a path attaining $k_y$ avoids $v$. Their concatenation, in the order $y,r,x$, is a walk that avoids the inner vertices of the subpath. Erasing closed subwalks gives a return path from $y$ to $x$ and hence a cycle containing the subpath.
\end{proof}

We use the averaging over random vertex orderings in~\cite[Section~3]{MV} to obtain inequalities for the labels at the ends of the edges. Restricting the order of the vertices after the first also gives a polynomial-time search for a path.

\begin{lemma}
\label{lem:averaging}
Let $G$ be a digraph with nonnegative edge weightings $w$ and $z$, and put $b=w-z$. Choose a uniform random ordering of $V(G)$, and let $\beta$ be the probability that some path of $b$-weight greater than one has its vertices after the first in decreasing order. Then there are labels $s_u\in[0,1]$ and numbers $t_{uv}\ge 0$ such that, for every $uv\in E(G)$,
\begin{equation}
\label{eq:ordered-average}
(1-\beta)w(uv)\le s_u-s_v+t_{uv}+z(uv)\,.
\end{equation}
For every nonnegative edge weighting $f$ of $G$, we have $\sum_{uv\in E(G)}f(uv)t_{uv}\le 2S(f)$.
\end{lemma}

\begin{proof}
The assertion is vacuous when $V(G)=\varnothing$. For an ordering and a set $T\subseteq V(G)$, let $F_u(T)$ be the largest $b$-weight of a path starting at $u$ whose subsequent vertices lie in $T\setminus\{u\}$ and occur in decreasing order. The path of length zero is allowed. Put $g_u(T)=\min\{1,F_u(T)\}$. This quantity takes values in $[0,1]$ and depends only on the ordered list of vertices of $T\setminus\{u\}$.

Insert an extra marker into a uniformly chosen gap, so the extended ordering is uniform on the vertices together with the marker. Write $T$ for the set of vertices preceding the marker and $P_v$ for the set of vertices preceding $v$. Put $s_u=\E g_u(T)$ and define
\begin{equation*}
A_{uv}=\E\bigl[g_u(P_v\cup\{v\})-g_u(P_v)\bigr]\,.
\end{equation*}
We also put $L_{uv}=\E[g_u(T)-g_u(T\setminus\{v\})]$. Both increments are nonnegative. For fixed $u$, the increments defining $A_{uv}$ telescope along the ordering, so $\sum_v A_{uv}\le 1$. To bound the other sum, write $N=|V(G)|$ and let $a_j$ be the mean of $g_u$ on the first $j$ vertices. Deleting a uniformly chosen vertex from this ordered list gives a uniform ordered list of size $j-1$. As $|T|$ is uniform on $\{0,\ldots,N\}$, it follows that
\begin{equation*}
\sum_v L_{uv}=\frac{1}{N+1}\sum_{j=1}^N j(a_j-a_{j-1})\le 1\,.
\end{equation*}
The inequality uses $0=a_0\le a_1\le\cdots\le a_N\le 1$.

Let $\mathcal A$ be the event that there is a path as in the statement. For $uv\in E(G)$, an edge $uv$ followed by a path counted by $F_v(P_v\setminus\{u\})$ gives a path counted by $F_u(P_v\cup\{v\})$. If $F_u(P_v\cup\{v\})\le 1$, this gives $b(uv)+g_v(P_v\setminus\{u\})\le g_u(P_v\cup\{v\})$. If $F_u(P_v\cup\{v\})>1$, then $\mathcal A$ occurs and $b(uv)+g_v(P_v\setminus\{u\})\le w(uv)+1$. In both cases,
\begin{equation*}
b(uv)+g_v(P_v\setminus\{u\})\le g_u(P_v\cup\{v\})+w(uv)\ind_{\mathcal A}\,.
\end{equation*}
Exchange $v$ with the marker. The list of vertices preceding the marker after the exchange, with $v$ omitted, is the original ordered list $P_v$. The uniform distribution of the extended ordering is invariant under the exchange, so $P_v$ and $T\setminus\{v\}$ have the same distribution as ordered lists. Hence $\E g_u(P_v)\le s_u$. Deleting $u$ from both lists and using that $g_v$ ignores $v$ gives $\E g_v(P_v\setminus\{u\})=\E g_v(T\setminus\{u\})=s_v-L_{vu}$. Taking expectations in the last display gives~\eqref{eq:ordered-average} with $t_{uv}=A_{uv}+L_{vu}$.

The contribution of $f(uv)A_{uv}$ summed over edges directed from $u$ is at most $M_u$. The contribution of $f(uv)L_{vu}$ summed over edges directed to $v$ is at most $M_v$. Summing these bounds gives $\sum_{uv\in E(G)}f(uv)t_{uv}\le 2S(f)$.
\end{proof}

To sum the inequalities in Lemma~\ref{lem:averaging}, we use an estimate for cuts in the sample. For a subdigraph $G$ of $D$, the weighting $f$ is inherited from $D$. For $x\in[0,1]^{V(G)}$ put $Q_G(x)=\sum_{uv\in E(G)}f(uv)(x_u-x_v)$ and $T_G(x)=\sum_{uv\in E(G)}f(uv)|x_u-x_v|$. When $x$ is binary, its coordinates equal to one define a set $X$. Then $Q_G(x)$ is the difference between the two totals of $f$ on edges crossing the cut defined by $X$, and $T_G(x)$ is their sum. Define
\begin{equation*}
\mathcal D(G)=\max_{x\in[0,1]^{V(G)}}\bigl(Q_G(x)-T_G(x)/2\bigr)\,.
\end{equation*}
A binary vector attains this maximum. Indeed, if $\theta$ is uniform on $[0,1]$ and $x_v^\theta=\ind_{\{\theta\le x_v\}}$, then $\E(x_u^\theta-x_v^\theta)=x_u-x_v$ and $\E|x_u^\theta-x_v^\theta|=|x_u-x_v|$. Thus the value at $x$ is an average of values at binary vectors.

\begin{proposition}
\label{prop:cuts}
Let $f$ be a nonnegative circulation on $D$. If $B$ is obtained by retaining each vertex independently with probability $1/2$, then $\E\mathcal D(D[B])=O(S(f))$.
\end{proposition}

For fixed labels on $V(D)$, the circulation equalities give $Q_D(x)=0$. Each edge survives with probability $1/4$, so $\E Q_{D[B]}(x|_B)=0$. Proposition~\ref{prop:cuts} controls the maximum when the labels depend on the sample. We prove it in Section~\ref{sec:cut-proof}.

\begin{proof}[Proof of the weighted cycle bound in Theorem~\ref{thm:circulation}]
Write $S=S(f)$ and $W=W(f,w)$. If $W=0$, any cycle in $D_f$ suffices, and such a cycle can be found by following positive edges until a vertex repeats. Let $K_0$ be an absolute constant such that $\E\mathcal D(D[B])\le K_0S$ in Proposition~\ref{prop:cuts}. For $W>0$, take a positive rational constant $c\le 1/(8(2K_0+15))$ and rescale $w$ so that $W=S/c$. We seek a cycle of weight at least one for the rescaled weights.

Retain each vertex independently with probability $1/2$ to obtain $B$ and set $G=D[B]$. Take $z$ from Lemma~\ref{lem:paths} and choose a uniform random ordering of $B$. If a path $P$ of $(w-z)$-weight greater than one has its vertices after the first in decreasing order, then $w(P)>1+\sum_{uv\in E(P)}z(uv)$. In the division of $P$ from Lemma~\ref{lem:paths}, some subpath must have weight greater than one. Closing this subpath to a cycle of $D$ gives the required cycle, since the weights $w$ are nonnegative.

Let $\beta_B$ be the probability, conditional on $B$, that there is such a path in $G$. Apply Lemma~\ref{lem:averaging} to $G$ with $b=w-z$, and put $J_B=\sum_{uv\in E(G)}f(uv)(t_{uv}+z(uv))$. Removing edges can only decrease each $M_v$, so $\E J_B\le 5S$ by~\eqref{eq:path-penalty} and Lemma~\ref{lem:averaging}. If $W_B=\sum_{uv\in E(G)} f(uv)w(uv)$, summing~\eqref{eq:ordered-average} gives $(1-\beta_B)W_B\le Q_G(s)+J_B$. Also, $(1-\beta_B)w(uv)\ge 0$ implies $(s_v-s_u)_+\le t_{uv}+z(uv)$, where $(a)_+=\max\{a,0\}$. Therefore
\begin{equation*}
T_G(s)=Q_G(s)+2\sum_{uv\in E(G)}f(uv)(s_v-s_u)_+\le Q_G(s)+2J_B\,.
\end{equation*}
Using $Q_G(s)\le\mathcal D(G)+T_G(s)/2$ gives $(1-\beta_B)W_B\le 2\mathcal D(G)+3J_B$. Now $\E W_B=W/4$ and $W_B\le W$. The bound from Proposition~\ref{prop:cuts} and $\E J_B\le 5S$ give
\begin{equation*}
W/4-W\E\beta_B\le \E[(1-\beta_B)W_B]\le (2K_0+15)S\,.
\end{equation*}
Since $W=S/c$, our choice of $c$ gives $\E\beta_B\ge 1/8$. This proves the weighted cycle bound upon undoing the rescaling.

For rational input, the same trial gives an algorithm. For each prospective starting vertex $u\in B$, delete $u$ and retain only edges directed from later to earlier vertices in the chosen ordering. The resulting digraph is acyclic. Process the vertices from first to last, computing the maximum $(w-z)$-weight of a path starting at each vertex and recording a path attaining it. A path can stop at the current vertex or continue along an edge to a vertex already processed. Then try each edge of $G$ directed from $u$ as the first edge and use the recorded continuation. This finds a path of the required weight whenever one exists for the ordering.

The distances defining $z$ and the paths used to close a subpath can be found by shortest-path computations with nonnegative lengths, minimizing the number of edges among paths of minimum auxiliary length. Every trial uses polynomially many operations. For rational input the weights can be put over common denominators of polynomial bit length, and each path uses at most $|V(D)|-1$ edges. Thus the computations and comparisons take polynomial time, as does sampling the set and the ordering in expectation. Independent trials succeed in a constant expected number of repetitions.
\end{proof}

\section{The estimate for cuts}
\label{sec:cut-proof}

We use a probabilistic inequality for a matrix with independent row variables. Index its $N$ columns by $1,\ldots,N$. For each of finitely many rows $i$ let $N_i$ be a subset of the columns, and write $d_i=|N_i|$. For $x\in\{0,1\}^N$ and $y\in\{0,1\}$ put $m_i(x,y)=|\{j\in N_i:x_j\ne y\}|$ and $m_i(x)=\min_{y\in\{0,1\}}m_i(x,y)$.

\begin{lemma}
\label{lem:matrix}
For each row $i$, let $c_{ij}\in\mathbb R$ for $j\in N_i$, with $|c_{ij}|\le 2$ and $\sum_{j\in N_i}c_{ij}=0$. Let the $I_i$ be independent and uniform on $\{0,1\}$. Then for an absolute constant $K>0$ we have
\begin{equation}
\label{eq:matrix-bound}
\E\max_{x\in\{0,1\}^N}
\sum_i\left[\left(I_i-\tfrac12\right)\sum_{j\in N_i}c_{ij}x_j-\tfrac18 I_i m_i(x)\right]\le KN\,.
\end{equation}
\end{lemma}

The bound depends on the number of columns. The zero row sums allow us to replace $x_j$ by $x_j-y$ in a row and choose $y$ to limit the number of nonzero terms. We prove the lemma in Section~\ref{sec:matrix-proof}.

\begin{proof}[Proof of Proposition~\ref{prop:cuts}]
First suppose that $f$ takes integer values. Write $G=D[B]$ and let $I_v=\ind_{\{v\in B\}}$. For vertices $i,j$ put $a_{ij}=f(ji)-f(ij)$, extending $f$ by zero on missing edges. The circulation equalities give zero row and column sums. For each $B$ fix a binary vector $x$ on $V(D)$ whose restriction to $B$ attains $\mathcal D(G)$. We use this restriction when evaluating $Q_G(x)$ and $T_G(x)$. Collecting terms with label $x_j$ and using the zero column sums gives
\begin{equation}
\label{eq:regroup}
Q_G(x)=\sum_{i,j}\left(I_i-\tfrac12\right)I_j a_{ij}x_j\,.
\end{equation}
Independently of $B$, assign each vertex to $L$ or $R$ independently with equal probability. Let $H$ be the part of the sum in~\eqref{eq:regroup} with $i\in L$ and $j\in R$. Since $a_{ii}=0$ and each ordered pair of distinct vertices lies in $L\times R$ with probability $1/4$, we have $Q_G(x)=4\E[H\mid B]$.

Put $N=\sum_{j\in B\cap R}M_j$. Each vertex lies in $B\cap R$ with probability $1/4$, so the unconditional expectation of $N$ is $S(f)/4$.

Condition on $L$, $R$ and $B\cap R$. For each $j\in B\cap R$ take $M_j$ columns with a common label $\widetilde x_h=x_j$, where $h$ indexes a column. There are $N$ columns. In row $i\in L$, take the first $|a_{ij}|$ columns of $j$ with entry $\operatorname{sgn}(a_{ij})$. This is possible since $|a_{ij}|\le M_j$. Let $N_i$ consist of the columns taken for row $i$, let $d_i=|N_i|$, and write $b_i$ for the sum of its entries $\sigma_{ih}$. Set $\mu_i=b_i/d_i$ when $d_i>0$ and $\mu_i=0$ otherwise. The entries $c_{ih}=\sigma_{ih}-\mu_i$, for $h\in N_i$, have sum zero and absolute value at most two.

The remaining bits $I_i$ for $i\in L$ are independent and uniform under the conditioning. Lemma~\ref{lem:matrix} applies even though the labels $\widetilde x_h$ may depend on these bits. Comparing the column labels in row $i$ with $x_i$ shows that
\begin{equation*}
\sum_{i\in L}I_i m_i(\widetilde x)\le
\sum_{i\in L}\sum_{j\in B\cap R} I_i |a_{ij}|\,|x_i-x_j|\le T_G(x)\,.
\end{equation*}
The last inequality uses $|a_{ij}|\le f(ij)+f(ji)$ and counts each unordered pair at most once. Thus the contribution of the $c_{ih}$ to $\E H$ is at most $KS(f)/4+\E T_G(x)/8$, where $K$ is the constant in Lemma~\ref{lem:matrix}.

The contribution of the row means to $H$ is $\sum_h \widetilde x_h Z_h$, where $Z_h=\sum_{i\in L:\,h\in N_i}(I_i-\tfrac12)\mu_i$. Conditional on the split and the right-hand sample, independence gives
\begin{equation*}
\E\left[\sum_h Z_h^2\mid L,R,B\cap R\right]=\tfrac14\sum_{i\in L}b_i^2/d_i\,.
\end{equation*}
Here and below we set $b_i^2/d_i=0$ for an empty row. To bound the mean of this quotient, condition only on $i\in L$. For each vertex $j\ne i$, membership in $B\cap R$ is independent and has probability $1/4$. Writing $\bar d_i=\E[d_i\mid i\in L]$, we have $\E[b_i\mid i\in L]=0$ and
\begin{equation*}
\E[b_i^2\mid i\in L]=\operatorname{Var}(d_i\mid i\in L)
=\tfrac{3}{16}\sum_j a_{ij}^2\le M_i\bar d_i\,.
\end{equation*}
The last inequality uses $|a_{ij}|\le M_i$ and $\bar d_i=\tfrac14\sum_j|a_{ij}|$. If $\bar d_i=0$, the row is empty with probability one. Otherwise, $|b_i|\le d_i$ gives $\bar d_i b_i^2/d_i\le b_i^2+|\bar d_i-d_i||b_i|$. Taking conditional expectations and applying Cauchy--Schwarz yields $\E[b_i^2/d_i\mid i\in L]\le 2M_i$. Since each $i$ lies in $L$ with probability $1/2$, it follows that $\E\sum_h Z_h^2\le S(f)/4$. Using $|\widetilde x_h Z_h|\le 1+Z_h^2$ and $\E N=S(f)/4$, the row means contribute at most $S(f)/2$ to $\E H$.

Combining the two contributions and multiplying by four gives $\E Q_G(x)\le \E T_G(x)/2+(K+2)S(f)$. The choice of $x$ proves the desired bound for integer $f$. Both sides are homogeneous in $f$, so this also proves it for rational $f$. For real $f$, use the cycle decomposition from Section~\ref{sec:preliminaries} and approximate its coefficients by nonnegative rationals. The resulting rational circulations converge to $f$. For fixed $B$, $\mathcal D(D[B])$ is a maximum of finitely many linear functions of $f$, and there are finitely many choices of $B$. Thus $\E\mathcal D(D[B])$ and $S(f)$ are continuous, giving the same bound for $f$.
\end{proof}

\section{Proof of Lemma~\ref{lem:matrix}}
\label{sec:matrix-proof}

Discard empty rows and order the remaining rows by nonincreasing $d_i$, using a fixed order to break ties. A comparison label in row $i$ is a bit $y$ that is used to replace $x_j$ by $x_j-y$ on $N_i$. We assign probabilities to comparison labels using the fixed row sets and the comparison labels chosen in earlier rows. We bound the number of disagreements in terms of $m_i(x)$ and combine the logarithms of these probabilities with an exponential estimate for the row bits.

Choose a positive absolute constant $\varepsilon$ with $10\varepsilon\le 1/8$. Then choose positive absolute constants $\lambda$ and $\eta$ in this order so that $\lambda(2+\varepsilon)^2\le 2\varepsilon$ and $\eta\le\lambda\varepsilon/4$.

\subsection{Probabilities for comparison labels}

For each column $j$, maintain a label $r_j\in\{0,1\}$ and a nonnegative integer $q_j$, initially both zero. Write $\sigma=((r_j,q_j))_{j=1}^N$ for the current state. In row $i$ let $a$ be a majority label among the $r_j$ on $N_i$, choosing zero in a tie. Put $S=\{j\in N_i:r_j=a\}$ and let $t$ be the $\lceil |S|/2\rceil$-th smallest of the $q_j$ on $S$. Since $|S|\ge d_i/2$, at least $d_i/4$ of these counters are at most $t$ and at least $d_i/4$ are at least $t$. Set $\rho=1/(2(1+t)^2)$, $\pi(a)=1-\rho$ and $\pi(1-a)=\rho$.

Upon choosing $y=a$, increase $q_j$ by one on $S$. Upon choosing $y=1-a$, set $(r_j,q_j)=(y,0)$ on all of $N_i$. Leave the other entries unchanged and write $\sigma_y$ for the resulting state. The probabilities and the two possible updates are determined by the row and the current state.

For a sufficiently large absolute constant $A>0$, define
\begin{equation*}
U(\sigma,x)=\sum_{j=1}^N\left[(A+\eta q_j)\ind_{\{r_j\ne x_j\}}+\frac{8}{1+q_j}\right]\,.
\end{equation*}
This is nonnegative and is at most $(A+8)N$ in the initial state. The reciprocal terms bound the cost of choosing the current majority label. When the opposite label agrees with most entries of $x$ in the row, changing the labels decreases the terms for incorrect entries.

\begin{lemma}
\label{lem:comparison}
For every state $\sigma$, nonempty row $i$ and vector $x\in\{0,1\}^N$, there is a comparison label $y$ with $m_i(x,y)\le 10m_i(x)$ and
\begin{equation}
\label{eq:comparison}
d_i\log\frac{1}{\pi(y)}+U(\sigma_y,x)-U(\sigma,x)\le\eta m_i(x,y)\,.
\end{equation}
\end{lemma}

\begin{proof}
Write $d=d_i$. Choose $y=a$ if $m_i(x,a)\le 9d/10$, and choose $y=1-a$ otherwise. The label $y=1-a$ minimizes $m_i(x,y)$ whenever it is chosen. If $y=a$ and $a$ fails to minimize $m_i(x,y)$, then $m_i(x)=d-m_i(x,a)\ge d/10$. Thus $m_i(x,y)\le 10m_i(x)$.

Suppose first that $y=a$. Since $\rho\le 1/2$, we have $-\log(1-\rho)\le 2\rho$. For each $j\in S$ with $q_j\le t$, incrementing $q_j$ decreases the reciprocal term by
\begin{equation*}
\frac{8}{(1+q_j)(2+q_j)}\ge\frac{4}{(1+t)^2}=8\rho\,.
\end{equation*}
There are at least $d/4$ such columns, so these decreases sum to at least $2\rho d$. The remaining increases in $U$ come from the $\eta q_j$ terms on columns in $S$ with $x_j\ne a$, and their sum is at most $\eta m_i(x,a)$. This proves~\eqref{eq:comparison} for $y=a$.

Suppose next that $y=1-a$, and put $M=m_i(x,y)<d/10$. Before the update at least $d/2-M$ labels in $S$ disagree with $x$, and afterwards exactly $M$ labels in the row disagree. The terms with coefficient $A$ therefore decrease by at least $A(d/2-2M)\ge 3Ad/10$. The reciprocal terms increase by at most $8d$. Among the columns in $S$ with $q_j\ge t$, at least $d/4-M\ge 3d/20$ have $r_j\ne x_j$. Setting their counters to zero decreases the terms proportional to $\eta$ by at least $3\eta td/20$. Consequently,
\begin{equation*}
U(\sigma,x)-U(\sigma_y,x)\ge d\left(\frac{3A}{10}-8+\frac{3\eta t}{20}\right)\,.
\end{equation*}
Since $\log(1+t)=o(t)$ as $t\to\infty$, we may choose $A$ depending only on $\eta$ such that $\log(1/\rho)=\log 2+2\log(1+t)\le 3A/10-8+3\eta t/20$ for every $t\ge 0$. With this choice, $U(\sigma,x)-U(\sigma_y,x)\ge d\log(1/\pi(y))$, which proves~\eqref{eq:comparison}.
\end{proof}

\subsection{An exponential estimate for one row}

For row $i$ and column $j\in N_i$, let $\xi$ be a possible column label, $y$ a comparison label and $b$ a row bit, all in $\{0,1\}$. Define
\begin{equation*}
u_{ij}(\xi;y,b)=\lambda\left[\left(b-\tfrac12\right)c_{ij}(\xi-y)+\left(\tfrac{\varepsilon}{4}-\varepsilon b\right)\ind_{\{\xi\ne y\}}\right]\,.
\end{equation*}
For fixed $\xi,y$, let $\E_b$ denote expectation over a uniform bit $b$. We have $\E_b\exp(u_{ij}(\xi;y,b))\le 1$. If $\xi=y$, the expectation equals one. Otherwise it is
\begin{equation*}
e^{-\lambda\varepsilon/4}
\cosh\left(\frac{\lambda}{2}\bigl(c_{ij}(\xi-y)-\varepsilon\bigr)\right)
\le \exp\left(-\frac{\lambda\varepsilon}{4}+\frac{\lambda^2(2+\varepsilon)^2}{8}\right)\le 1\,.
\end{equation*}
Here $\cosh v\le \exp(v^2/2)$ follows from $(2k)!\ge 2^k k!$ in the power series, and $\lambda(2+\varepsilon)^2\le 2\varepsilon$.

In each column maintain a pair $p_j=(p_j(0),p_j(1))$ of real numbers, initially both zero. In row $i$, set $p'_j(\xi)=p_j(\xi)+u_{ij}(\xi;y,b)$ for $j\in N_i$ and $\xi\in\{0,1\}$, and set $p'_j=p_j$ for the other columns. Put $L(p_j)=\log(e^{p_j(0)}+e^{p_j(1)})$ and $\Delta_j(y,b)=L(p'_j)-L(p_j)$. For fixed $p_j$ and $y$, the number $e^{\Delta_j(y,b)}$ is a weighted average of $e^{u_{ij}(0;y,b)}$ and $e^{u_{ij}(1;y,b)}$ with weights proportional to $e^{p_j(0)}$ and $e^{p_j(1)}$. Its expectation is at most one, so convexity of the exponential gives
\begin{equation}
\label{eq:row-exponential}
\E_b\exp\left(\frac{1}{d_i}\sum_{j\in N_i}\Delta_j(y,b)\right)\le\frac{1}{d_i}\sum_{j\in N_i}\E_be^{\Delta_j(y,b)}\le 1\,.
\end{equation}

Write $p=(p_j)_{j=1}^N$ and $s=(\sigma,p)$ for the full state. For the current row, $s_{b,y}=(\sigma_y,p')$ is the successor state, where $p'=(p'_j)_{j=1}^N$. We use the nonnegative function
\begin{equation*}
F(s,x)=U(\sigma,x)+\sum_{j=1}^N\bigl(L(p_j)-p_j(x_j)\bigr)\,.
\end{equation*}
Each term $L(p_j)-p_j(x_j)$ is nonnegative. In the initial state $s_0$, all $p_j$ are zero, so $F(s_0,x)\le (A+8+\log 2)N$. For the current row put $W_s(b,y)=\pi(y)\exp(d_i^{-1}\sum_{j\in N_i}\Delta_j(y,b))$.
We scale the summand in~\eqref{eq:matrix-bound} by~$\lambda$ and write
\begin{equation*}
g_i(b,x)=\lambda\left[\left(b-\tfrac12\right)\sum_{j\in N_i}c_{ij}x_j-\tfrac18 b\,m_i(x)\right]\,.
\end{equation*}
For a fixed state and row, the probabilities $\pi(y)$ are fixed before $b$ is exposed. Hence~\eqref{eq:row-exponential} gives $\E_b\sum_{y\in\{0,1\}}W_s(b,y)\le\sum_{y\in\{0,1\}}\pi(y)=1$.

\begin{lemma}
\label{lem:transition}
For every nonempty row $i$, state $s$, bit $b$ and vector $x\in\{0,1\}^N$, there is a comparison label $y$ such that
\begin{equation}
\label{eq:transition}
\exp\left(\frac{g_i(b,x)+F(s_{b,y},x)-F(s,x)}{d_i}\right)\le W_s(b,y)\,.
\end{equation}
\end{lemma}

\begin{proof}
Take $y$ from Lemma~\ref{lem:comparison} and write $M=m_i(x,y)$. The zero row sum gives
\begin{equation*}
\sum_{j\in N_i}u_{ij}(x_j;y,b)-g_i(b,x)
=\frac{\lambda\varepsilon M}{4}+\lambda b\bigl(m_i(x)/8-\varepsilon M\bigr)\ge\eta M\,.
\end{equation*}
The inequality uses $M\le 10m_i(x)$, $10\varepsilon\le 1/8$ and $\lambda\varepsilon/4\ge\eta$. In the change from $F(s,x)$ to $F(s_{b,y},x)$, the change in the contribution of column $j\in N_i$ is $\Delta_j(y,b)-u_{ij}(x_j;y,b)$. Combining the bound above with~\eqref{eq:comparison} for the change in $U$ gives
\begin{equation*}
g_i(b,x)+F(s_{b,y},x)-F(s,x)\le d_i\log W_s(b,y)\,.
\end{equation*}
Dividing by $d_i$ and exponentiating proves~\eqref{eq:transition}.
\end{proof}

\subsection{Column labels chosen after the row bits}

\begin{proof}[Proof of Lemma~\ref{lem:matrix}]
Let the nonempty rows be $1,\ldots,k$ in the chosen order. If $k=0$, the sum in~\eqref{eq:matrix-bound} is zero. For $i\in\{1,\ldots,k+1\}$, fix a state $s$ and a number $\tau>0$ with $\tau\ge d_\ell$ for $i\le\ell\le k$. Let $x$ be any function of $I_i,\ldots,I_k$ with values in $\{0,1\}^N$. Through $x$, the comparison label from Lemma~\ref{lem:transition} can depend on all these bits. We prove by backward induction that
\begin{equation}
\label{eq:suffix}
\E\exp\left(\frac{\sum_{\ell=i}^{k}g_\ell(I_\ell,x)-F(s,x)}{\tau}\right)\le 1\,.
\end{equation}
For $i=k+1$ this follows from $F(s,x)\ge 0$. For $i\le k$, the row sizes are nonincreasing, so it suffices to prove the inequality for $\tau=d_i$. Jensen's inequality with the concave function $t\mapsto t^{d_i/\tau}$ then gives it for all $\tau\ge d_i$.

Condition on $I_i=b$ and put $T=\sum_{\ell=i+1}^k g_\ell(I_\ell,x)$. For each realization of the remaining bits, use the label $y$ supplied by Lemma~\ref{lem:transition} and multiply~\eqref{eq:transition} by $\exp((T-F(s_{b,y},x))/d_i)$. Bounding the right-hand side by the sum over both labels gives
\begin{equation*}
\exp\left(\frac{g_i(b,x)+T-F(s,x)}{d_i}\right)
\le\sum_{y\in\{0,1\}}W_s(b,y)\exp\left(\frac{T-F(s_{b,y},x)}{d_i}\right)\,.
\end{equation*}
For each of the two summands, $b$ and $y$ determine the successor state and the coefficient $W_s(b,y)$ independently of the remaining bits. With $I_i=b$ fixed, the other bits are still independent and uniform, and $x$ is a function of them. We may therefore apply the induction hypothesis to each summand with $\tau=d_i$, because $d_\ell\le d_i$ for $\ell>i$. The conditional expectation of the right-hand side is at most $\sum_{y\in\{0,1\}} W_s(b,y)$. Averaging over $b$ proves~\eqref{eq:suffix}.

Choose $x$ to attain the maximum in~\eqref{eq:matrix-bound} separately for each realization of the bits, using a fixed rule to break ties. Applying~\eqref{eq:suffix} with $i=1$ and $s=s_0$, Jensen's inequality gives $\E\sum_{i=1}^{k}g_i(I_i,x)\le \E F(s_0,x)\le (A+8+\log 2)N$. Dividing by the fixed positive constant $\lambda$ gives~\eqref{eq:matrix-bound}.
\end{proof}

\section{Fractional cycle partitions and corollaries}
\label{sec:fractional}

The dual of the linear programme for a fractional cycle partition allows real edge weights. To apply the weighted assertion of Theorem~\ref{thm:circulation}, we first remove flow along negative-weight cycles and then replace the edge weights by nonnegative ones without changing the remaining cycle weights.

\begin{proof}[Proof of the equivalence in Theorem~\ref{thm:circulation}]
Work in $D_f$ and write $\mathcal C$ for its set of cycles. Minimize $\sum_{C\in\mathcal C}\alpha_C$ subject to the edge equalities in the theorem and $\alpha_C\ge 0$. The constraints are feasible by the cycle decomposition in Section~\ref{sec:preliminaries}. The dual maximizes $W(f,w)$ over real edge weights $w(e)$ with $w(C)\le 1$ for each $C\in\mathcal C$.

Fix a feasible $w$ with $W(f,w)>0$. While some cycle has negative weight and positive flow on all its edges, subtract from each of its edges the smallest flow on that cycle. Each step preserves the circulation equalities, increases the objective and removes at least one edge with positive flow. The resulting circulation $f'$ satisfies $W(f',w)\ge W(f,w)>0$ and $S(f')\le S(f)$, and $D_{f'}$ has no negative-weight cycle.

Add an extra source with an edge of weight zero to each vertex of $D_{f'}$. Let $p_v$ be the minimum weight of a path from this source to $v$. Every closed walk in the enlarged digraph can be split at repeated vertices into cycles of $D_{f'}$ and hence has nonnegative weight. Appending an edge $uv$ to a path attaining $p_u$ and erasing closed subwalks gives $p_v\le p_u+w(uv)$. Thus $w'(uv)=w(uv)+p_u-p_v$ is nonnegative. The differences telescope on cycles, and~\eqref{eq:balance} for $f'$ gives $W(f',w')=W(f',w)$. Every cycle in $D_{f'}$ is also a cycle in $D_f$, so $w'(C)=w(C)\le 1$ on $D_{f'}$.

Apply the weighted assertion of Theorem~\ref{thm:circulation} in $D_{f'}$ with the restriction of $f'$ and the edge weighting $w'$. It gives $W(f',w')\le S(f')/c$, whence $W(f,w)\le S(f)/c$. Linear programming duality now gives the required coefficients. Conversely, for any nonnegative edge weighting $w$, multiplying each edge equality by its weight and summing gives $W(f,w)=\sum_{C\in\mathcal C}\alpha_Cw(C)$. Since the coefficients sum to at most $S(f)/c$ and some coefficient is positive, a cycle has weight at least $cW(f,w)/S(f)$.
\end{proof}

\begin{proof}[Proof of Corollary~\ref{thm:cycle}]
The degree equalities make the function $f(e)=1$ on $E(D)$ a nonzero circulation. Since $D_f=D$, $W(f,w)=w(D)$ and $S(f)\le n$, the weighted assertion of Theorem~\ref{thm:circulation} gives~\eqref{eq:cycle}.
\end{proof}

\begin{proof}[Proof of Corollary~\ref{cor:rooted-path}]
Fix $r\in V(D)$. If $m=0$, the path with vertex $r$ and no edges suffices. Otherwise, giving every edge weight one in Corollary~\ref{thm:cycle} gives a cycle of length $\ell\ge cm/n$. As in~\cite[Lemma~3.3]{JST}, take a shortest path from $r$ to a vertex of this cycle, which exists by strong connectivity. It meets the cycle only at its last vertex. Continue from that vertex along the cycle for $\ell-1$ edges. The resulting path has length at least $\ell-1\ge\ell/2$, since $\ell\ge 2$. This gives the corollary with half the constant from Corollary~\ref{thm:cycle}.
\end{proof}


\begin{samepage}
\section*{Declaration on the use of AI}

The authors acknowledge the use of AI tools during the preparation of this work. With input from ChatGPT-6.2, the authors obtained the proofs of Lemma~\ref{lem:matrix} and Proposition~\ref{prop:cuts}. For the matrix inequality, discussions with ChatGPT-6.2 led to the choice of the potential function and to the backward induction that combines the exponential estimates for individual rows. For the cut estimate, these discussions led to the reduction to the matrix inequality by randomly partitioning the vertex set and conditioning on the sampled vertices in one part. The authors also used ChatGPT-6.2 to assist in numerical computation, checking proofs and improving exposition. The authors take full responsibility for the final manuscript, including all aspects of the work developed with AI assistance.

\end{samepage}

\end{document}